\documentclass[a4paper,11pt,oneside]{article}

\usepackage[english]{babel}
\usepackage[T1]{fontenc}
\usepackage[utf8]{inputenc}

\usepackage[pdftex,unicode]{hyperref}
\hypersetup{pdftitle=Fractional Orienteering Problem with Application to Tourist Trip Design}
\hypersetup{pdfauthor=Ondřej Sokol and Vladimír Holý and Jan Pelikán}

\usepackage{color}
\definecolor{mycolor}{rgb}{0.00, 0.30, 0.60}
\hypersetup{colorlinks=true, linkcolor=mycolor, anchorcolor=mycolor, citecolor=mycolor, filecolor=mycolor, urlcolor=mycolor}
\definecolor{light-gray}{gray}{0.65}

\usepackage[margin=80pt]{geometry}
\usepackage[authoryear]{natbib}

\usepackage{amsmath}
\usepackage{amssymb}
\usepackage{graphicx}
\usepackage[group-minimum-digits=3]{siunitx}

\usepackage{algorithm}
\usepackage{algpseudocode}
\usepackage{listings}

\usepackage{booktabs}

\begin{document}

\begin{center}
{\Large \bfseries Fractional Orienteering Problem: \\ Ant Colony Heuristic and Application to Tourist Trip Design}

\end{center}

\begin{center}
{\bfseries Ondřej Sokol} \\
Prague University of Economics and Business \\
Winston Churchill Square 4, 130 67 Prague 3, Czechia \\
\href{mailto:ondrej.sokol@vse.cz}{ondrej.sokol@vse.cz} \\
\end{center}

\begin{center}
{\bfseries Vladimír Holý} \\
Prague University of Economics and Business \\
Winston Churchill Square 4, 130 67 Prague 3, Czechia \\
\href{mailto:vladimir.holy@vse.cz}{vladimir.holy@vse.cz} \\
\end{center}

\noindent
\textbf{Abstract:}
We consider a variant of the orienteering problem that seeks to maximize the ratio of the total time spent at visited nodes to the total travel time. Since the objective function is expressed as a ratio of two linear functions, the problem can be formulated as an integer linear fractional program and subsequently linearized using the Charnes--Cooper transformation. To address larger instances, we develop an algorithm based on the ant colony metaheuristic, which can be applied in practice to efficiently solve the problem. The pheromone-based learning mechanism allows the algorithm to identify beneficial combinations of nodes that may not appear attractive when considered individually, making it particularly well suited to the structure of the problem. Finally, we illustrate the applicability of the model through a real-life example of tourist trip design.
\\

\\

\\

\section{Introduction}
\label{sec:intro}

A group of tourists has arrived in Prague and wants to visit its sights. It is, of course, impossible to experience everything the city has to offer so they have to choose which sights to skip and which to see in what order. Their goal is not to visit as many places as they can in their limited time of stay but rather to enjoy the day and visit sights only if it does not mean too much walking. In other words, they want to use their time efficiently and maximize the ratio of time spent at places of interest and time traveling between them.

In general, such task of selecting places of interest and finding a route for tourists is known in the literature as the tourist trip design problem (TTDP). There are many variations of the problem with different objectives and constraints. For a survey on the TTDP literature, see \cite{Souffriau2010}, \cite{Gavalas2014a}, and \cite{Lim2019}.

The TTDP is closely related to the orienteering problem (OP) \citep{Vansteenwegen2007}. The OP dates back to \cite{Tsiligirides1984} and \cite{Golden1987} with the initial motivation of selecting the optimal checkpoints (nodes) and finding the optimal route for orienteering participants to achieve maximum total score. It can be seen as a combination of two classical combinatorial problems---the knapsack problem (KP) and the traveling salesman problem (TSP) \citep{Vansteenwegen2011}---belonging to the class of vehicle routing problems with profits (VRPP) \citep{Feillet2005}. For a textbook treatment of the OP, see \cite{Vansteenwegen2019}. For a survey on the OP literature, see \cite{Vansteenwegen2011}, \cite{Archetti2014}, and \cite{Gunawan2016}.

Let us get back to our formulation of the problem. What stands out in our model in contrast to the TTDP and OP literature is the objective function in the form of the ratio of time spent at places of interest and time traveling between them. We also include mandatory places of interest in our formulation, similarly to e.g.\ \cite{Salazar-Aguilar2014} and \cite{Chen2015}. Both of these features are quite natural in the context of tourism---a typical tourist visits the must-see sights (such as the Old Town Square and Charles Bridge in Prague) and then stops at some other sights which do not significantly lengthen the tour. Our proposed objective function captures exactly this behavior. As the objective function is in the form of ratio, the model is formulated as an integer linear fractional program. A fractional objective function was also used in similar problems such as the fractional KP \citep{Ishii1977} and fractional VRPP \citep{Baldacci2020}. To our knowledge, however, a fractional objective function was not used in the literature in the context of the TTDP and the OP\footnote{Besides our preliminary results in \cite{Sokol2022} and \cite{Holy2025}. In \cite{Sokol2022}, we present a case study on a sightseeing tour in Pilsen solved as an integer linear program. In \cite{Holy2025}
we provide an outline of the first version of our ant colony algorithm, without details or parameter tuning.}. 
The fractional modification of the classical OP and its application to the TTDP is therefore the first contribution of the paper.

The classical OP is known to be NP-hard as it combines characteristics of both the TSP and the knapsack problem \citep{Vansteenwegen2011, Gunawan2016}. Consequently, the proposed fractional OP is also NP-hard.
Although the model can be linearized using the Charnes--Cooper transformation, heuristics must be used to efficiently solve large instances. For this purpose, we propose an algorithm based on the ant colony optimization. It was succesfully used for the OP and its variations e.g.\ by \cite{Liang2002}, \cite{Ke2008}, \cite{Schilde2009}, \cite{Montemanni2011}, and \cite{Verbeeck2014}. However, our particular formulation requires a non-trivial adjustment of the basic ant colony optimization due to mandatory nodes, among others. The derivation of an efficient heuristic algorithm is therefore the second contribution of the paper.

The rest of the paper is structured as follows. In Section \ref{sec:lit}, we review the related literature on the orienteering problem. In Section \ref{sec:problem}, we formulate the model as an integer linear fractional program, as well as use the Charnes--Cooper transformation to reformulate the model as an integer linear program. In Section \ref{sec:ant}, we describe a modification of the ant colony optimization tailored for our problem. In Section \ref{sec:app}, we apply our model to a variety of classical TSP instances, including finding the optimal tourist trip in Prague. We conclude the paper in Section \ref{sec:con}.

\section{Literature Review}
\label{sec:lit}

Since its introduction by \cite{Tsiligirides1984} and \cite{Golden1987}, the orienteering problem (OP) has become a widely studied optimization problem with applications in logistics, transportation, crowdsourcing, and tourism. The OP has also appeared in the literature under several alternative names, including the maximum collection problem \citep{Balas1989}, the selective traveling salesman problem \citep{Laporte1990}, and the bank robber problem \citep{Awerbuch1998}. More generally, the OP belongs to the broader class of vehicle routing problems with profits (VRPP), where servicing every customer is not required and the objective is to maximize the collected benefit from a selected subset of locations.

One of the earliest extensions of the OP is the multiple-route variant. \cite{Butt1994} generalized the classical OP to the case of multiple tours, and \cite{Chao1996a} subsequently introduced the term team orienteering problem (TOP). The TOP seeks a set of routes rather than a single route and has become one of the most extensively studied members of the orienteering family. Numerous further extensions have since been proposed to capture practical requirements arising in real-world applications.

A major stream of research concerns the incorporation of temporal constraints. In the orienteering problem with time windows (OPTW), each location must be visited within a predefined interval \citep{Righini2009}. Such constraints naturally arise in tourist trip design because attractions, museums, restaurants, and other points of interest typically operate only during specific opening hours. The team orienteering problem with time windows (TOPTW) combines multiple routes with time-window restrictions and has become one of the most widely used models in tourism applications \citep{Vansteenwegen2009a}. Further temporal realism is introduced in the time-dependent orienteering problem (TDOP), in which travel times vary over time due to congestion or other dynamic effects \citep{Verbeeck2014}. Time-dependent models are particularly relevant in urban tourism, where traffic conditions can significantly affect itinerary feasibility and quality.

Another important line of research addresses uncertainty. In stochastic variants of the OP, travel times, travel costs, rewards, or even node availability may be uncertain \citep{Campbell2011}. Such models aim to generate routes that remain effective under varying conditions and are therefore suitable for applications where tourist preferences, travel conditions, or attraction accessibility cannot be predicted with certainty. Closely related robust optimization approaches seek solutions that perform well across multiple scenarios rather than being optimal for a single deterministic input.

Multi-objective extensions represent another important research direction. While the classical OP seeks to maximize the collected score, practical applications often require balancing multiple conflicting objectives. Proposed formulations consider combinations of reward maximization, travel-time minimization, route balancing, environmental sustainability, and customer satisfaction \citep{Schilde2009a}. In tourist trip design, multi-objective models are particularly attractive because itinerary quality depends not only on the number of visited attractions but also on subjective aspects such as interest diversity, comfort, and overall visitor experience.

\section{Problem Formulation}
\label{sec:problem}

We present the mathematical formulation of the problem. The tourist is required to construct a feasible route that starts at a given starting node, visits all mandatory nodes, and may optionally visit other non-mandatory nodes, before returning to the starting node. The closed route must form a single connected cycle without subcycles and must respect a maximum total duration $T$. Let $N$ denote the total number of nodes. Among these, $M$ nodes are designated as mandatory, including the starting node. Without loss of generality, we label the starting node as 1 and the remaining mandatory nodes from 2 to $M$. The travel time between nodes $i$ and $j$ is denoted by $D_{ij}$, while the time spent at node $i$ is denoted by $E_i$. The goal is to determine a route that maximizes the total time spent visiting points of interest relative to the travel time, thereby achieving the most efficient allocation of time between traveling and visiting.

\subsection{Model with Miller--Tucker--Zemlin Constraints}
\label{sec:problemModelMTZ}

We start by specifying the optimization model, which relies on two sets of variables. The binary variable $x_{ij}$ takes the value 1 if the tourist travels directly from node $i$ to $j$, and 0 otherwise. Additionally, auxiliary variables $u_i$ are introduced to enforce anti-cyclic (subtour elimination) constraints and ensure the feasibility of the route \citep{Miller1960,Desrochers1991}. The variable $u_i$ represent the relative position of node $i$ in the route.

The model is then given by
\begin{equation} 
z = \max \ \frac{ \displaystyle \sum_{i=1}^N \sum_{\substack{j=1\\j\neq i}}^N E_i x_{ij} }{ \displaystyle \sum_{i=1}^N \sum_{\substack{j=1\\j\neq i}}^N D_{ij} x_{ij} } \label{eq:obj} 
\end{equation} 
subject to 
\begin{align} \sum_{\substack{i=1\\i\neq k}}^N x_{ik} &= \sum_{\substack{j=1\\j\neq k}}^N x_{kj}, & k = 1,\dots,N, \label{con:arr} \\
\sum_{\substack{i=1\\i\neq k}}^N x_{ik} &= 1, & k = 1,\ldots,M, \label{eq:man} \\
\sum_{\substack{i=1\\i\neq k}}^N x_{ik} &\leq 1, & k = M+1,\ldots,N, \label{eq:opt} \\
\sum_{i=1}^N \sum_{\substack{j=1\\j\neq i}}^N \left(D_{ij}+E_j\right)x_{ij} &\leq T, \label{eq:time} \\
2 \leq u_k &\leq N, & k = 2,\dots,N, \label{eq:cap} \\
u_i-u_j+1 &\leq (N-1)(1-x_{ij}), & i = 2,\dots,N, \; j = 2,\dots,N, \; i\neq j, \label{eq:anti} \\
x_{ij} &\in\{0,1\}, & i,j=1,\ldots,N, \; i\neq j. \label{eq:bin}
\end{align}

The objective function \eqref{eq:obj} maximizes the ratio between the total time spent visiting points of interest and the total travel time along the selected route. This ratio can be interpreted as a measure of route efficiency, favoring itineraries that allocate a larger proportion of time to visiting activities relative to travel.

The constraints \eqref{con:arr} enforce flow conservation at each node, ensuring that for every node $j$, the number of incoming arcs equals the number of outgoing arcs. This guarantees route continuity and prevents the route from starting or ending at intermediate nodes. The constraints \eqref{eq:man} ensure that every mandatory node is visited exactly once. The constraints \eqref{eq:opt} ensure that each optional node is visited at most once. Together with the flow-conservation constraints \eqref{con:arr}, this implies that every optional node either has one incoming and one outgoing arc or is not visited at all. The constraint \eqref{eq:time} imposes the upper bound $T$ on the total duration of the route, accounting for both travel times and the time spent at visited nodes. The constraints \eqref{eq:cap} and \eqref{eq:anti} are subtour elimination constraints of the Miller--Tucker--Zemlin (MTZ) type. These constraints prevent the formation of disconnected cycles and ensure that the solution corresponds to a single feasible tour. Finally, the constraints \eqref{eq:bin} declare that variables $x_{ij}$ must be binary.

The proposed formulation belongs to the class of integer fractional programming models, as the objective function consists of a ratio of two linear expressions. Due to this fractional objective function, the problem is non-linear and non-convex, and is therefore NP-hard.

\subsection{Charnes--Cooper Transformation with MTZ Constraints}
\label{sec:problemTransMTZ} 

Similarly to \cite{Pelikan2020}, we apply the Charnes--Cooper transformation to handle the fractional objective function. This classical technique converts a linear fractional programming problem into an equivalent formulation with a linear objective function by appropriately scaling the decision variables \citep{Charnes1962, Charnes1973}.

Let us define the transformed variables as
\begin{align}
y_{ij} &= w x_{ij}, &i = 1, \ldots, N, \: j = 1, \ldots, N, \\
v_{i} &= w u_{i}, &i = 1, \ldots, N,
\end{align}
where
\begin{equation}
w = \left( \sum_{i=1}^N \sum_{j=1}^N {D_{ij}} x_{ij} \right)^{-1}.
\end{equation}
By construction, $w > 0$ for any feasible route with positive travel time.

The model is then reformulated as
\begin{equation}
z = \max \ \sum_{i=1}^N \sum_{j=1}^N E_{i} y_{ij} \label{eq:cc_obj}
\end{equation}
subject to
\begin{align}
\sum_{i=1}^N \sum_{j=1}^N {D_{ij}} y_{ij} &= 1, \label{eq:cc_denom} \\
\sum_{i=1}^N y_{ik} &= \sum_{j=1}^N y_{kj} & k = 1,\dots,N, \label{eq:cc_arr} \\
\sum_{i=1}^N y_{ik} &= w, & k = 1, \ldots M, \label{eq:cc_man} \\
\sum_{i=1}^N \sum_{j=1}^N \left( D_{ij} + E_j \right) y_{ij} &\leq T w, \label{eq:cc_time} \\
2 w \leq v_k &\leq N w, & k = 2,\dots, N, \label{eq:cc_cap} \\
v_i - v_j + w &\leq \left( N - 1 \right) \left(w - y_{ij} \right), & i = 2,\dots, N, \: j = 2,\dots,N, \label{eq:cc_anti} \\
-K \left( 1 - x_{ij} \right) \leq y_{ij} - w &\leq K \left( 1 - x_{ij} \right) & i = 1, \ldots, N, \: j = 1, \ldots, N, \label{eq:cc_biny1} \\
-K x_{ij} \leq y_{ij} &\leq K x_{ij} & i = 1, \ldots, N, \: j = 1, \ldots, N, \label{eq:cc_biny2} \\
x_{ii} &= 0 & i = 1, \ldots, N, \label{eq:cc_tmz_self_x} \\
y_{ii} &= 0 & i = 1, \ldots, N, \label{eq:cc_tmz_self_y} \\
x_{ij} &\in \{0,1\}, & i = 1, \ldots, N, \: j = 1, \ldots, N. \label{eq:cc_bin}
\end{align}

The constraint \eqref{eq:cc_denom} is the normalization constraint associated with the transformation. The constraints \eqref{eq:cc_arr}--\eqref{eq:cc_anti} are the constraints from the original model multiplied by $w$ and rewritten in terms of the new variables $y_{ij}$. The constraints \eqref{eq:cc_biny1} and \eqref{eq:cc_biny2} are used to enforce the correct relationship between binary variables $x_{ij}$ and $y_{ij}$. If $y_{ij} = t$, then $x_{ij}$ must be assigned value of $1$. Similarly, if $y_{ij} = w$, then $x_{ij}$ can be $0$. Constraints \eqref{eq:cc_tmz_self_x} and \eqref{eq:cc_tmz_self_y} ensure that self loops are not feasible. The parameter $K$ is a suitable constant to ensure that only one of the constraints \eqref{eq:cc_biny1} and \eqref{eq:cc_biny2} is active based on the value of $x_{ij}$. However, determining a suitable value for $K$ is not a straightforward task in the case of the MTZ formulation. For this reason, among others, we recommend using the formulation with DFJ constraints presented in Section \ref{sec:problemTransDFJ}.

The resulting formulation is an integer linear program. While the Charnes--Cooper transformation enables the use of standard linear programming solvers, the problem remains NP-hard due to its combinatorial structure. Consequently, finding an exact optimal solution is computationally feasible only for small problem instances. For larger instances, the solution time grows rapidly, making it necessary to rely on heuristics to obtain high-quality solutions within reasonable computational limits.

\begin{figure}
    \centering
    \includegraphics[width=1\linewidth]{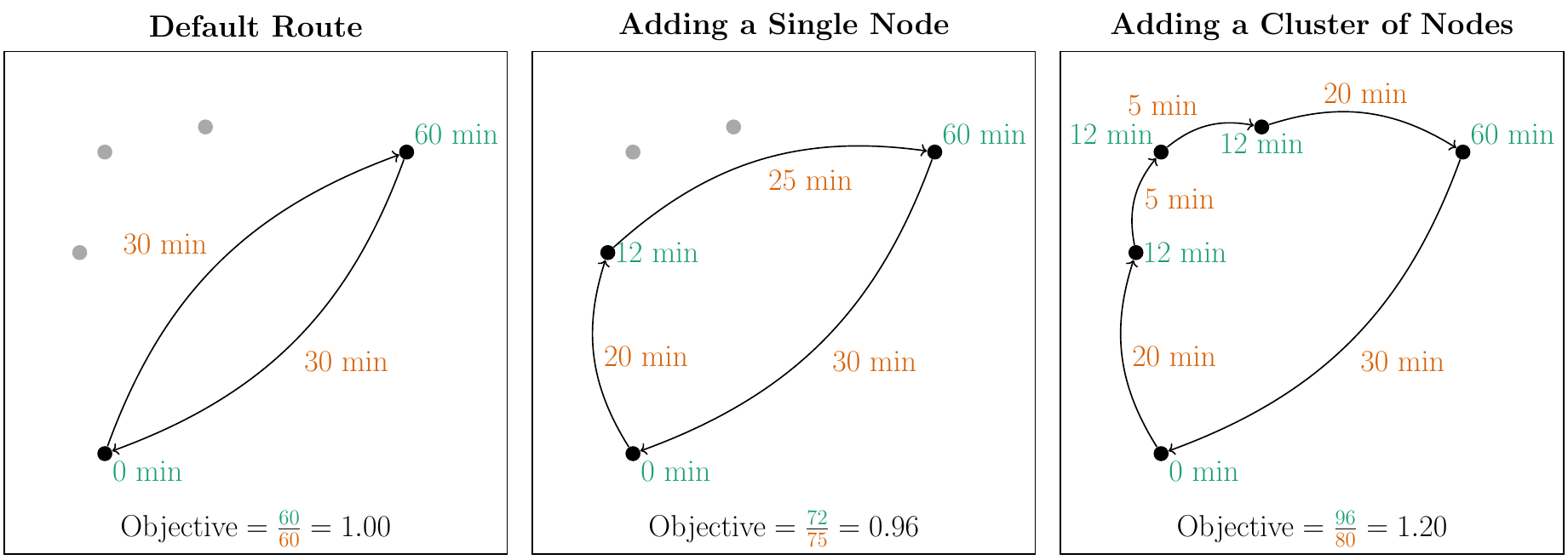}
    \caption{Examples of route construction.}
    \label{fig:graph}
\end{figure}

\subsection{Model with Dantzig--Fulkerson--Johnson Constraints}
\label{sec:problemModelDFJ} 

The basic model can alternatively be formulated using the Dantzig--Fulkerson--Johnson (DFJ) subtour elimination constraints \citep{Dantzig1954}. As in the previous formulation, the binary variable $x_{ij}$ takes the value 1 if the tourist travels directly from node $i$ to node $j$, and 0 otherwise. In contrast to the MTZ formulation, no auxiliary ordering variables are required. Let $\mathcal{N}=\{1,\ldots,N\}$ denote the set of all nodes and let $\mathcal{M}=\{1,\ldots,M\}$ denote the set of mandatory nodes, including the starting node~1. 

The model is given by 
\begin{equation} z = \max \ \frac{ \displaystyle \sum_{i=1}^{N}\sum_{\substack{j=1\\
j\neq i}}^{N} E_i x_{ij} }{ \displaystyle \sum_{i=1}^{N}\sum_{\substack{j=1\\
j\neq i}}^{N} D_{ij}x_{ij} } \label{eq:dfj_obj} \end{equation} 
subject to 
\begin{align} 
\sum_{\substack{i=1\\i\neq k}}^{N}x_{ik} &= \sum_{\substack{j=1\\j\neq k}}^{N}x_{kj}, && k=1,\ldots,N, \label{eq:dfj_flow} \\
\sum_{\substack{i=1\\i\neq k}}^{N}x_{ik} &=1, && k=1,\ldots,M, \label{eq:dfj_mandatory} \\ 
\sum_{\substack{i=1\\i\neq k}}^{N}x_{ik} &\leq 1, && k=M+1,\ldots,N, \label{eq:dfj_optional} \\ 
\sum_{i=1}^{N} \sum_{\substack{j=1\\j\neq i}}^{N} \left(D_{ij}+E_j\right)x_{ij} &\leq T, \label{eq:dfj_time} \\ 
\sum_{i\in S}\sum_{\substack{j\in S\\j\neq i}}x_{ij} &\leq |S|-1, && S\subseteq\mathcal{N}\setminus\{1\}, \quad |S|\geq 2, \label{eq:dfj_subtour} \\
x_{ij} &\in\{0,1\}, && i,j=1,\ldots,N,\quad i\neq j. \label{eq:dfj_binary} \end{align}

The objective function \eqref{eq:dfj_obj} maximizes the ratio of the total time spent at visited points of interest to the total travel time. Because a visited node has exactly one outgoing arc, its visiting time $E_i$ is included exactly once in the numerator. The flow-balance constraints \eqref{eq:dfj_flow} ensure that the number of incoming arcs equals the number of outgoing arcs at every node. 

The constraints \eqref{eq:dfj_mandatory} require each mandatory node, including the starting node, to be visited exactly once. The constraints \eqref{eq:dfj_optional} ensure that an optional node is visited at most once. Together with the flow-balance constraints, they imply that an optional node has either one incoming and one outgoing arc or no incident selected arcs. 

The constraint \eqref{eq:dfj_time} limits the total duration of the tour, including both travel times and the time spent at visited nodes. The DFJ constraints \eqref{eq:dfj_subtour} exclude every cycle formed by a subset of nodes that does not contain the starting node. Consequently, all visited nodes belong to a single closed tour containing node~1. 

Unlike the MTZ formulation, the DFJ formulation does not require auxiliary ordering variables. However, the number of DFJ constraints is exponential in the number of nodes. Therefore, for larger instances, these constraints are typically generated dynamically as lazy constraints during the branch-and-cut procedure. Finally, the restrictions \eqref{eq:dfj_binary} define the arc-selection variables as binary and exclude self-loops by defining them only for $i\neq j$.

\subsection{Charnes--Cooper Transformation with DFJ Constraints} 
\label{sec:problemTransDFJ} 

We apply the Charnes--Cooper transformation by defining \begin{equation} 
y_{ij} = w x_{ij}, \qquad i = 1, \ldots, N, \: j = 1, \ldots, N, \end{equation} where \begin{equation} w = \left( \sum_{i=1}^N \sum_{j=1}^N D_{ij} x_{ij} \right)^{-1}. 
\end{equation} 
By construction, $w > 0$ for any feasible route with positive travel time. The transformed model with DFJ subtour elimination constraints is then given by 
\begin{equation} 
z = \max \ \sum_{i=1}^N \sum_{\substack{j=1\\j\neq i}}^N E_i y_{ij} \label{eq:cc_dfj_obj} 
\end{equation} 
subject to 
\begin{align} \sum_{i=1}^N \sum_{\substack{j=1\\j\neq i}}^N D_{ij} y_{ij} &= 1, \label{eq:cc_dfj_denom} \\
\sum_{\substack{i=1\\i\neq k}}^N y_{ik} &= \sum_{\substack{j=1\\j\neq k}}^N y_{kj}, & k=1,\ldots,N, \label{eq:cc_dfj_flow} \\
\sum_{\substack{i=1\\i\neq k}}^N y_{ik} &= w, & k=1,\ldots,M, \label{eq:cc_dfj_man} \\
\sum_{\substack{i=1\\i\neq k}}^N y_{ik} &\leq w, & k=M+1,\ldots,N, \label{eq:cc_dfj_flow_cons} \\
\sum_{i=1}^N \sum_{\substack{j=1\\j\neq i}}^N \left(D_{ij}+E_j\right)y_{ij} &\leq Tw, \label{eq:cc_dfj_time} \\
\sum_{i\in S} \sum_{\substack{j\in S\\j\neq i}} x_{ij} &\leq |S|-1, & S\subseteq\{2,\ldots,N\}, \quad |S|\geq 2, \label{eq:cc_dfj_subtour} \\ 
y_{ij} &\leq Kx_{ij}, & i,j=1,\ldots,N,\; i\neq j, \label{eq:cc_dfj_link1} \\ 
y_{ij} &\leq w, & i,j=1,\ldots,N,\; i\neq j, \label{eq:cc_dfj_link2} \\ 
y_{ij} &\geq w-K(1-x_{ij}), & i,j=1,\ldots,N,\; i\neq j, \label{eq:cc_dfj_link3} \\ 
y_{ij} &\geq 0, & i,j=1,\ldots,N,\; i\neq j, \label{eq:cc_dfj_nonneg_y} \\ 
w &\geq 0, \label{eq:cc_dfj_nonneg_w} \\ 
x_{ij} &\in\{0,1\}, & i,j=1,\ldots,N,\; i\neq j. \label{eq:cc_dfj_bin} \end{align}

The constraint \eqref{eq:cc_dfj_denom} normalizes the denominator of the original fractional objective function. The flow-balance constraints \eqref{eq:cc_dfj_flow} ensure that, for each visited node, the number of incoming and outgoing arcs is identical after scaling. The constraints \eqref{eq:cc_dfj_man} enforce that all mandatory nodes are included in the route, while the time constraint \eqref{eq:cc_dfj_time} limits the total duration of the route, including both travel times and visiting times. The constraints \eqref{eq:cc_dfj_flow_cons} ensure that the optional nodes are not visited more than once.

The subtour elimination constraints \eqref{eq:cc_dfj_subtour} are the DFJ constraints. They exclude disconnected cycles that do not contain the starting node. In contrast to the MTZ formulation, no auxiliary ordering variables are required. Since the number of DFJ constraints is exponential in the number of nodes, they are typically not enumerated explicitly. Instead, they can be added dynamically as lazy constraints during the branch-and-cut procedure. 

The linking constraints \eqref{eq:cc_dfj_link1}--\eqref{eq:cc_dfj_link3} enforce the relationship $y_{ij} = w x_{ij}$. Here $K = 1 / \min{D_{ij}}$. If $x_{ij}=0$, then \eqref{eq:cc_dfj_link1} implies $y_{ij}=0$. If $x_{ij}=1$, then \eqref{eq:cc_dfj_link2} and \eqref{eq:cc_dfj_link3} imply $y_{ij}=w$. The remaining constraints define the domains of the variables.

\section{Ant Colony Optimization}
\label{sec:ant}

To tackle larger instances, we propose a heuristic algorithm based on ant colony optimization \citep{Dorigo2006}, adapted to the specifics of our problem. In this approach, an initial route is constructed using only the mandatory nodes, which is then improved in a second phase through local search by incorporating optional nodes. As in standard ant colony optimization, pheromone values on the graph edges are regularly updated to guide the construction of subsequent routes.

Ant colony optimization has been successfully applied to the orienteering problem and several of its variants, including the classical orienteering problem, the team orienteering problem, and versions with time windows and time-dependent travel times \citep{Liang2002, Ke2008, Schilde2009, Montemanni2011, Verbeeck2014}. Common elements of these approaches include pheromone-guided route construction, local improvement procedures, and iterative pheromone updates that balance exploration and exploitation. In most existing studies, the objective is to maximize the total collected score or minimize the total distance. In contrast, the fractional orienteering problem considered in this paper maximizes a ratio of those two quantities, which creates additional challenges because inserting a node may decrease the objective even when it would be beneficial in the long run. The proposed algorithm adapts the ant colony optimization framework to this setting.

\subsection{Motivation}
\label{sec:antMotive}

The classical orienteering problem maximizes the total score of a route as the sum of the scores of all visited nodes. Since the scores are positive, adding a node to the route always increases the objective. This, however, is not the case for our fractional orienteering problem. Adding a node does not necessarily increase the objective; in fact, it can even decrease it. This behavior is illustrated in Fig. \ref{fig:graph}. When a node is far from the current route and the time spent at the node is low (i.e., the score in the context of the classical OP is low), adding it can reduce the objective. Adding further nodes, however, may increase the objective beyond its original value.

This phenomenon is associated with the complex structure of the problem, which necessitates an algorithm capable of efficiently escaping local optima. Although classical TSP and OP also face this issue, it is even more pronounced in our fractional OP. Ant colony optimization is particularly well suited in this context, as the pheromone mechanism allows the algorithm to favor nodes that may not be beneficial individually but provide significant gains when combined with other nodes.

\subsection{Description of the Approach}
\label{sec:antAlgo}

Algorithm \ref{alg:short} begins by initializing the pheromone matrix $\varphi$, the incumbent $ \textbf{z}^{best}$, which is used as the best objective value found so far, and $\textbf{z}^{M,best}$, which represents the best objective value from routes over just mandatory nodes. A finite number of generations $I$ are executed, and in each generation, a colony of $J$ ants independently constructs candidate solutions. Each ant first builds a feasible backbone that visits all $M$ mandatory nodes; see Algorithm \ref{alg:mand}. Starting at an initial node (e.g., $x=1$), the next mandatory node $y$ is selected from those not yet in the route, with a weight proportional to $\big((1-\beta)\,\varphi_{xy}\big)^{\alpha} + \beta\,\bar{\varphi}$, where $\bar{\varphi}$ is the average pheromone among the admissible edges. 
The probability of selecting a candidate is obtained by normalizing the corresponding weights over the set of all feasible candidates.
The exponent, hyperparameter $\alpha$, amplifies differences in pheromone intensity, while $\beta$ injects randomness to maintain diversity across ants. Each chosen edge $x \to y$ is appended to the route $R$ and recorded in the visited-edge matrix $V$, and the current node is updated to $x \leftarrow y$ until all mandatory nodes are covered. After the routes over mandatory nodes are found, $\textbf{z}^{M,best}$ is updated.

After a feasible backbone $R$ is constructed, the algorithm performs local improvement through iterative edge replacement; see Algorithm \ref{alg:edge}. An edge $x \to y \in R$ is chosen for removal with a weight proportional to $(1-\beta)\left(\frac{1}{\varphi_{xy}}\right)^{\alpha} + \beta\,\bar{\varphi}$, biasing the search toward refining weakly supported segments. The algorithm then proposes inserting a new intermediate node $z \notin R$ between $x$ and $y$. With probability $\theta$, the choice of $z$ is pheromone-driven, favoring pairs $(x \to z)$ and $(z \to y)$ relative to the removed edge via $(\varphi_{xz})^{\alpha}(\varphi_{zy})^{\alpha}\left(\frac{1}{\varphi_{xy}}\right)^{\alpha}$; otherwise, $z$ is selected deterministically to maximize the objective function $\mathbf{z}\big((R \setminus (x \to y)) \cup (x \to z) \cup (z \to y)\big)$. 
Again, the resulting weights are normalized over all feasible candidate nodes before sampling.
Each proposed modification is screened for feasibility: if $(x \to z)$ is already present in $V$, the matrix of already used edges for this ant, or if the updated route violates the global time limit $T$, the change is rejected and the improvement loop is terminated for that ant. Otherwise, the replacement is committed and the new edges are added to the matrix of already used edges $V$. 
The matrix $V$ stores previously used edges. For the purpose of cycle prevention, edges are treated as undirected, meaning that an edge between nodes $i$ and $j$ is considered visited regardless of whether it was traversed as $i \to j$ or $j \to i$. This mechanism is designed to discourage cycles and redundant revisits.

The route-improvement phase terminates when the selected insertion is infeasible. This is a deliberate design choice motivated by the fractional objective function. Unlike the classical orienteering problem, additional node insertions do not necessarily increase solution quality and may lead to long routes with a lower ratio of visiting time to travel time. Preliminary experiments indicated that allowing repeated searches for alternative insertions frequently produced such routes, while only marginally improving the final objective value.

Once the improvement phase ends, the resulting route $R$ is evaluated by the objective function $\textbf{z}(\cdot)$. After all $J$ ants complete their construction and improvement, the pheromone matrix undergoes evaporation and reinforcement; see Algorithm \ref{alg:pher}. Evaporation applies a uniform decay $\varphi \leftarrow (1-\gamma)\,\varphi$, which limits the influence of outdated information and helps prevent stagnation. Reinforcement then deposits additional pheromone on edges visited by sufficiently good solutions: for each ant $j$ with route $R_j$ and edge set $V_j$, if $\mathbf{z}(R_j) > z^{best}$, then every edge $x \to y \in V_j$ receives an increment $\frac{\mathbf{z}(R_j) - \textbf{z}^{M,best}}{J}$. This selective update scheme amplifies structural patterns that correlate with high objective values, while evaporation preserves exploratory capacity. After that, the global incumbent $(R^{best}, \textbf{z}^{best})$ is updated if any new route $R_j$ is superior to the best solution found so far. 

Across generations, the interplay between construction, local improvement, and pheromone updates shapes the exploration–exploitation balance. The hyperparameters $\alpha$ (pheromone sensitivity), $\beta$ (randomness weight), $\gamma$ (evaporation/reinforcement rate), and $\theta$ (probability of pheromone-based vs. deterministic choice) jointly control search behavior. Larger $\alpha$ sharpens preferences for strong trails, smaller $\beta$ reduces stochasticity, larger $\gamma$ accelerates forgetting to stimulate exploration, and intermediate $\theta$ blends stochastic and greedy moves. By iteratively biasing ants toward promising edges while maintaining diversity and enforcing feasibility by checking the time limit, the algorithm converges toward high-quality routes under the given objective $\mathbf{z}(\cdot)$ and constraints.

The implementation and benchmark instances are publicly available at \citep{SokolACOFOP}.

\begin{algorithm}[H]
\small
  \textbf{Input:} \\ 
  \hspace*{\algorithmicindent}  $I, J$: number of generations, number of ants: scalars,  \\
  \hspace*{\algorithmicindent}  $T,N,M$: time limit, number of nodes, number of mandatory nodes; scalars,  \\
  \hspace*{\algorithmicindent}  $D$: travel time between nodes; matrix of size $N \times N$, \\
  \hspace*{\algorithmicindent}  $E$: time spent at node; vector of size $N$, \\
  \hspace*{\algorithmicindent}  $ \textbf{z}(\cdot)$: objective function, \\
  \hspace*{\algorithmicindent}  $ t(\cdot)$: total time function, \\
  
  \hspace*{\algorithmicindent} $\alpha$: hyperparameter for edge weighting, \\
  \hspace*{\algorithmicindent} $\beta$: hyperparameter for the weight of random choice, \\
  \hspace*{\algorithmicindent} $\gamma$: hyperparameter for pheromone update rate, \\
  \hspace*{\algorithmicindent} $\theta$: hyperparameter for choice between best improvement and random choice, \\
  
  \textbf{Output:} \\
  \hspace*{\algorithmicindent}  $R$: sequence of nodes. \\

\begin{algorithmic}[1]
\State{$\textbf{z}^{best} := 0$}  \Comment{set the best objective value found so far}
\State{$\textbf{z}^{M,best} := 0$}  \Comment{set the best objective value of route with only mandatory nodes}
\State{initialize matrix of pheromones $\varphi$} 
\For{$i \in \{1,\dots,I\}$} \Comment{loop through generations}
\For{$j \in \{1,\dots,J\}$} \Comment{loop through ants}
     \State{find mandatory route $R_j$ and matrix of visited edges $V_j$ using $D, T, M, E, \alpha, \varphi$}
     \State{update $\textbf{z}^{M,best}$} 
     \State{improve route $R_j$ and update $V_j$ using $\varphi, \alpha, \theta, V_j, D, T, E$}
     \If{$t(R) > T$}  \Comment{if time constraint is not fulfilled}
        \State{\textbf{break}} 
    \EndIf
     \State{compute $\textbf{z}(R_j)$} \Comment{Evaluate the found routes}
\EndFor    
     \State{update $\varphi$ using $\gamma, \{R_1,\dots,R_J \}, \{V_1,\dots,V_J \}, \textbf{z}^{M,best}$}
     \State{update best route $R^{best}$ and its objective value $\textbf{z}^{best}$}
\EndFor
\State{\Return best route $R^{best}$}
\end{algorithmic}
\caption{Ant colony optimization---overview.}
\label{alg:short}
\end{algorithm}

\begin{algorithm}[H]
\small
  \textbf{Input:} \\ 
  \hspace*{\algorithmicindent} $M$: number of mandatory nodes; scalar,  \\
  
  \hspace*{\algorithmicindent} $\phi$: matrix of pheromones, \\
  \hspace*{\algorithmicindent} $\alpha$: hyperparameter for edge weighting, \\
  \hspace*{\algorithmicindent} $\beta$: hyperparameter for the weight of random choice, \\
  
  \textbf{Output:} \\
  \hspace*{\algorithmicindent}  $R$: route, sequence of nodes, \\
  \hspace*{\algorithmicindent}  $V$: set of visited edges. \\

\begin{algorithmic}[1]
\State{$x := 1$}
\For{$k \in \{1,\dots,M-1\}$} \Comment{loop through the number of mandatory nodes}
\State{select next node $y \in \{2, \ldots, M \}, \, y \notin R$ with weight $$ \left( (1 - \beta) \varphi_{xy}  \right)^{\alpha} + \beta \bar{\varphi}$$}  \Comment{$\beta$ is the weight of random choice, $\bar{\varphi}$ is the average of all considered $\varphi_{xy}$ }
\State{$R := R \cup x \rightarrow y$} \Comment{node $y$ is added to the route} 
\State{save edge $x  \to y$ to $V$}
\State{$x := y$} \Comment{pick the last node of $R$}
\EndFor
\State{\Return $R$, $V$}
\end{algorithmic}
\caption{Ant colony optimization---find mandatory nodes.}
\label{alg:mand}
\end{algorithm}

\begin{algorithm}[H]
\small
  \textbf{Input:} \\ 
  \hspace*{\algorithmicindent} $\varphi$: matrix of pheromones, \\
  \hspace*{\algorithmicindent} $\alpha$: hyperparameter for edge weighting, \\
  \hspace*{\algorithmicindent} $\beta$: hyperparameter for the weight of random choice, \\
  \hspace*{\algorithmicindent} $\theta$: hyperparameter for choice between best improvement and random choice, \\
  
  \hspace*{\algorithmicindent}  $V$: set of visited edges, \\
  \hspace*{\algorithmicindent}  $ \textbf{z}(\cdot)$: objective function, \\
  \hspace*{\algorithmicindent}  $ t(\cdot)$: total time function, \\
  \hspace*{\algorithmicindent}  $ T$: route time limit, \\
  \hspace*{\algorithmicindent}  $R$: current route, sequence of nodes. \\
  
  \textbf{Output:} \\
  \hspace*{\algorithmicindent}  $R$: updated route, sequence of nodes, \\
  \hspace*{\algorithmicindent}  $V$: set of visited edges. \\

\begin{algorithmic}[1]
\Loop
\State{select an edge $x \to y \in R$ with weight \Comment{choose edge to remove}  $$ (1 - \beta)\left(\frac{1}{ \varphi_{xy}}\right)^{\alpha} + \beta \bar{\varphi} $$}  \Comment{$\beta$ is the weight of random choice, $\bar{\varphi}$ is the average of all considered $\varphi_{xy}$ }
\If{$\mathcal{U}(0,1) < \theta$} \Comment{pheromone vs. best-improvement choice}
\State{select node $z \notin R$ with weight 
$$
\left( \varphi_{xz}\right)^{\alpha} 
\left( \varphi_{zy}\right)^{\alpha} 
\left(\frac{1}{ \varphi_{xy}}\right)^{\alpha}
$$} 
\Else
\State{select node $z \notin R$ which maximizes 
$$
\textbf{z} \left( (R \setminus (x \to y)) \cup  (x\to z) \cup  (z \to y) \right)
$$} 
 \Comment{$\textbf{z}(\cdot)$ is the value of the objective function if node $z$ is added to $R$ }
\EndIf
\If{edge $x  \to z$ is already in $V$ \textbf{or} $t(R \setminus (x \to y)) \cup  (x\to z) \cup  (z \to y)) > T$} 
\Return{$R, V$} 
\EndIf
\State{$R =(R \setminus (x \to y)) \cup  (x\to z) \cup  (z \to y)$} \Comment{replace $x \to y$ by $x \to z$ and $y \to z$ in $R$}
\State{save edges $x \to z$ and $z \to y$ to $V$}
\EndLoop

\State{\Return $R, V$}
\end{algorithmic}
\caption{Ant colony optimization---improve route.}
\label{alg:edge}
\end{algorithm}

\begin{algorithm}[H]
\small
  \textbf{Input:} \\ 
  \hspace*{\algorithmicindent} $\varphi$: matrix of pheromones, \\
  \hspace*{\algorithmicindent} $\gamma$: hyperparameter for pheromone update rate, \\

    \hspace*{\algorithmicindent}  $ \textbf{z}(\cdot)$: objective function, \\
   \hspace*{\algorithmicindent}  $\{R_1,\dots,R_J \}$: set of node sequences, \\
   \hspace*{\algorithmicindent}  $\{V_1,\dots,V_J \}$: set of visited edges, \\
 \hspace*{\algorithmicindent} $\textbf{z}^{best}$: best objective value found so far, \\ 
 \hspace*{\algorithmicindent} $\textbf{z}^{M,best}$: best objective value obtained using only mandatory nodes.
  
  \textbf{Output:} \\
  \hspace*{\algorithmicindent} $\varphi$: pheromones. \\

\begin{algorithmic}[1]
\State{$\varphi = (1 - \gamma) \varphi$} \Comment{some pheromones evaporates}
\For{$ \{ R, V \} \in \{ \{R_1,V_1\},\dots, \{R_J,V_J\} \}$} \Comment{loop through all routes found}
\If{$z(R) > \textbf{z}^{best}$}
\For{$x \to y \in V$} \Comment{loop through visited nodes}
\State{$\varphi_{xy} = \varphi_{xy} + \gamma (\textbf{z}(R) - \textbf{z}^{M,best})/J)$}
\EndFor{}
\EndIf
\EndFor{}
\Return{$\varphi$}
\end{algorithmic}
\caption{Ant colony optimization---update pheromones.}
\label{alg:pher}
\end{algorithm}

\section{Application}
\label{sec:app}

This section demonstrates the practical use of the proposed algorithm in two distinct settings. 
First, we run test instance based on TSP library \citep{reinelt1995tsplib95} with various hyperparameters of the proposed algorithm.
This allows us to examine the behavior of the algorithm under controlled conditions and assess the sensitivity of its hyperparameters.
Second, we evaluate its performance on the variations of classical traveling salesman problem instances commonly used as benchmarks in the literature and compare the results with Gurobi \citep{gurobi11} using the Charnes--Cooper transformation of DFJ formulation of the problem. 
Third, we apply the algorithm to a real-world motivated case study focused on the tourist trip design in Prague. Together, these applications provide insight into both the robustness and the practical relevance of the method.

\subsection{Hyperparameter Tuning}
\label{sec:appClass}

To test the optimal parameter values of the algorithm, we used instances from the TSP library of \cite{reinelt1995tsplib95}; in particular, we used \texttt{a280}, \texttt{gil262}, and \texttt{pr299}. For each instance, we generated a vector of times spent~$E$, a list of mandatory nodes, and a route time limit that was set to be 30--60 percent longer than the shortest cycle through the mandatory nodes obtained using the nearest neighbor method. The instances were stored to ensure consistency across all runs.

We implemented the proposed ant colony algorithm in Python. With a time limit of 300 seconds per run, the method was executed ten times for different combinations of the parameters $\alpha$, $\beta$, $\gamma$, and $\theta$. Table~\ref{tab:tuning_summary} summarizes the variation in the objective values across the tested hyperparameter configurations and all runs. The differences between the best and worst solutions are relatively small for all three instances and the standard errors indicate limited variability across repeated runs. 

\begin{table}[ht] 
\centering 
\caption{Summary of the objective values obtained in the hyperparameter tuning experiments across all runs.} 
\label{tab:tuning_summary} 
\begin{tabular}{lSSS} 
\toprule {Instance} & {Best} & {Worst} & {Standard error} \\ 
\midrule \texttt{a280} & 0.769 & 0.747 & 0.005 \\ 
\texttt{gil262} & 0.915 & 0.856 & 0.012 \\ 
\texttt{pr299} & 0.730 & 0.662 & 0.012 \\ 
\bottomrule 
\end{tabular} 
\end{table}

Table \ref{tab:parameters} reports the average ranks of the individual hyperparameter settings. For each instance, parameter combinations were ranked according to the obtained objective value, and the resulting ranks were linearly transformed to the $[0,1]$ interval, where 0 corresponds to the best-performing parameter setting and 1 to the worst-performing setting for that instance. The reported values are averages of these standardized ranks across all instances and runs.
A closer inspection of Table indicates that no simple monotonic patterns emerge across the four parameters. Instead, performance appears to result from interactions among them, with different combinations occasionally producing locally better outcomes. For example, moderate values of $\alpha$ and $\gamma$ tended to yield competitive results across most settings, whereas larger values of $\gamma$ (such as $0.25$) led to more pronounced variability, especially when paired with larger values of $\beta$.

Across all three instances, the tested parameter configurations produced surprisingly consistent results. The standardized objective values differed by only a few percentage points, and even the extreme cases exhibited a spread of roughly 4 percent in objective value. This narrow range suggests that the algorithm is relatively robust with respect to the choice of hyperparameters and does not exhibit strong sensitivity to any single dimension of the parameter space.

The identified best-performing parameter set ($\alpha = 0.25$, $\beta = 0.1$, $\gamma = 0.1$, $\theta = 0.1$) achieved only a marginal improvement over nearby alternatives, reinforcing the conclusion that the algorithm's hyperparameters operate in a relatively flat performance landscape. The practical implication is that fine-tuning is not critical for achieving strong performance on classical TSP-type instances. This property is particularly important for methods intended for deployment in settings where manual parameter calibration is costly or infeasible.

\sisetup{
  output-decimal-marker = {.},
  table-number-alignment = center,
  table-format = 1.2
}

\begin{table}[ht]
\centering
\setlength{\tabcolsep}{4pt}
\caption{Standardized ranks for different values of the parameters $\alpha$, $\beta$, $\gamma$, and $\theta$ for the \texttt{a280}, \texttt{gil262}, and \texttt{pr299} instances.}
\label{tab:parameters}
\resizebox{\textwidth}{!}{
\begin{tabular}{
  l  
  l  
  S  S  S  S  S  S  S  S  S
}
\toprule
\multicolumn{2}{c}{} &
\multicolumn{3}{c}{$\gamma=0.05$} &
\multicolumn{3}{c}{$\gamma=0.1$} &
\multicolumn{3}{c}{$\gamma=0.25$} \\
\cmidrule(lr){3-5} \cmidrule(lr){6-8} \cmidrule(lr){9-11}
$\alpha$ & $\beta$ &
{$\theta=0.01$} & {$\theta=0.05$} & {$\theta=0.1$} &
{$\theta=0.01$} & {$\theta=0.05$} & {$\theta=0.1$} &
{$\theta=0.01$} & {$\theta=0.05$} & {$\theta=0.1$} \\
\midrule
0.0625 & 0.1  & 0.50 & 0.49 & 0.47 & 0.38 & 0.51 & 0.39 & 0.42 & 0.44 & 0.48 \\
0.0625 & 0.25 & 0.37 & 0.49 & 0.48 & 0.43 & 0.47 & 0.41 & 0.42 & 0.27 & 0.37 \\
0.0625 & 0.5  & 0.43 & 0.51 & 0.44 & 0.42 & 0.35 & 0.40 & 0.32 & 0.43 & 0.52 \\
0.125  & 0.1  & 0.54 & 0.41 & 0.29 & 0.48 & 0.40 & 0.53 & 0.45 & 0.38 & 0.47 \\
0.125  & 0.25 & 0.47 & 0.38 & 0.42 & 0.40 & 0.42 & 0.57 & 0.48 & 0.39 & 0.44 \\
0.125  & 0.5  & 0.53 & 0.46 & 0.39 & 0.45 & 0.34 & 0.30 & 0.48 & 0.42 & 0.54 \\
0.25   & 0.1  & 0.51 & 0.34 & 0.41 & 0.53 & 0.52 & 0.26 & 0.80 & 0.70 & 0.66 \\
0.25   & 0.25 & 0.47 & 0.39 & 0.42 & 0.40 & 0.38 & 0.51 & 0.77 & 0.63 & 0.58 \\
0.25   & 0.5  & 0.48 & 0.48 & 0.48 & 0.55 & 0.52 & 0.52 & 0.78 & 0.68 & 0.64 \\
0.5    & 0.1  & 0.54 & 0.48 & 0.42 & 0.73 & 0.52 & 0.45 & 0.84 & 0.76 & 0.75 \\
0.5    & 0.25 & 0.46 & 0.52 & 0.41 & 0.70 & 0.63 & 0.50 & 0.86 & 0.77 & 0.77 \\
0.5    & 0.5  & 0.38 & 0.38 & 0.48 & 0.69 & 0.53 & 0.66 & 0.86 & 0.77 & 0.77 \\
\bottomrule
\end{tabular}
}
\end{table}

\subsection{Comparison with MILP Solver}
\label{sec:com}

To compare the proposed ant colony optimization algorithm with an exact solution approach, we generated a vector of visiting times $E$, a set of mandatory nodes, and a route time limit for each TSPLIB instance \citep{reinelt1995tsplib95}. The time limit was chosen to be between 30\% and 300\% longer than the shortest tour through the mandatory nodes obtained using the nearest-neighbor heuristic, thereby ensuring the existence of feasible solutions while maintaining varying levels of difficulty across instances. To ensure reproducibility, all random components were generated using a seed determined by the size of the corresponding instance. The data generation and experimental scripts are publicly available in a GitHub repository \citep{SokolACOFOP}. Both the proposed ACO algorithm and the Gurobi solver were given a time limit of 300 seconds.  For Gurobi, this corresponds approximately to 550 work units. Gurobi was run with \texttt{MIPFocus}~$=1$, focusing on improving feasible solutions. The objective values obtained by both approaches are reported in Table~\ref{tab:aco_milp_comparison}.

\begin{table}[ht] 
\centering \small 
\setlength{\tabcolsep}{3.5pt} \caption{Comparison of objective values obtained by ACO and MILP. The higher objective value for each instance is highlighted in bold. The instances are based on the TSP library of \cite{reinelt1995tsplib95}. A dash indicates that the MILP did not find a feasible solution within the time limit.} 
\label{tab:aco_milp_comparison} 
\begin{tabular}{lrr@{\hspace{20pt}} lrr@{\hspace{20pt}} lrr } 
\toprule 
Instance & ACO & MILP & Instance & ACO & MILP & Instance & ACO & MILP \\ 
\midrule 
\texttt{a280} & \textbf{1.19} & 0.28 & \texttt{gr666} & 2.78 & -- & \texttt{pr439} & 1.00 & -- \\ 
\texttt{ali535} & 1.67 & -- & \texttt{kroA200} & \textbf{4.25} & 1.57 & \texttt{rat195} & \textbf{0.70} & 0.24 \\ 
\texttt{att532} & 1.21 & -- & \texttt{kroB200} & \textbf{2.05} & 0.60 & \texttt{rat575} & \textbf{1.88} & 0.28 \\ 
\texttt{brg180} & 179.33 & \textbf{185.43} & \texttt{lin318} & \textbf{0.95} & 0.28 & \texttt{rat783} & \textbf{1.91} & 0.12 \\ 
\texttt{d198} & 1.87 & \textbf{1.98} & \texttt{p654} & 1.28 & -- & \texttt{rd400} & \textbf{1.67} & 0.43 \\ 
\texttt{d493} & \textbf{0.87} & 0.10 & \texttt{pa561} & \textbf{2.19} & 1.25 & \texttt{si175} & \textbf{0.78} & 0.66 \\ 
\texttt{d657} & \textbf{1.98} & 0.18 & \texttt{pcb442} & 2.01 & -- & \texttt{si535} & 1.03 & -- \\ 
\texttt{fl417} & 0.73 & -- & \texttt{pr152} & 1.85 & -- & \texttt{ts225} & 0.83 & -- \\ 
\texttt{gil262} & \textbf{1.81} & 0.11 & \texttt{pr226} & 1.42 & -- & \texttt{tsp225} & \textbf{0.68} & 0.49 \\ 
\texttt{gr202} & \textbf{0.97} & 0.80 & \texttt{pr264} & \textbf{2.16} & 0.41 & \texttt{u159} & \textbf{1.72} & 0.79 \\ 
\texttt{gr229} & 1.56 & -- & \texttt{pr299} & 1.51 & \textbf{1.60} & \texttt{u574} & 1.54 & \textbf{1.59} \\ 
\texttt{gr431} & 1.55 & -- & & & & \texttt{u724} & \textbf{2.40} & 0.35 \\
\bottomrule 
\end{tabular} 
\end{table}

Table~\ref{tab:aco_milp_comparison} reveals a substantial difference between the performance of the proposed ACO algorithm and the MILP formulation solved by Gurobi 11 solver \citep{gurobi11}. The objective values reported for the MILP approach correspond to the best incumbent solutions found within the time limit. Among the 35 tested instances, the Gurobi solver found a feasible solution for only 20 instances within the imposed time limit, whereas the ACO algorithm produced a feasible solution for all instances. 

For the 20 instances for which both methods returned a feasible solution, the ACO algorithm achieved a higher objective value in 17 cases. The MILP approach outperformed ACO only on instances \texttt{brg180}, \texttt{d198}, \texttt{pr299}, and \texttt{u574}. In many cases, the differences were substantial. For example, on instances \texttt{d657}, \texttt{gil262}, \texttt{kroA200}, and \texttt{u724}, the objective value obtained by ACO was several times higher than that obtained by the MILP formulation. These results should not be interpreted as evidence that the ACO solutions are closer to the global optimum. As discussed previously, the exact formulation exhibits large optimality gaps even after 300 seconds of computation, often exceeding a thousand percent. 

The comparison, therefore, primarily demonstrates the practical difficulty of solving the proposed fractional formulation exactly and highlights the ability of the proposed ACO algorithm to identify high-quality feasible solutions.

\subsection{Prague Tourist Trip Design}
\label{sec:appPrague}

Next, we present a case study on tourist trip design in Prague. For this purpose, we compiled our own dataset containing 42 selected points of interest, each assigned a duration ranging from 15 to 180 minutes. Walking distances between points were calculated using the HERE Routing API \citep{hereR}, and no other means of transportation were considered. The distance matrix and duration data are provided in \cite{SokolACOFOP}. The goal is to find a route of no more than ten hours, starting and ending at Prague Main Train Station and passing through Prague Castle, that maximizes the ratio of time spent at points of interest to time spent walking.

As a benchmark, we employed the Gurobi solver (version~11) \citep{gurobi11}, called from Python using the official \textit{gurobipy} module, with a linearized formulation derived via the Charnes--Cooper transformation. The solver was run for 300~seconds (549 Gurobi's work units) with \texttt{MIPFocus}~$=1$. The final feasible solution was obtained after 270~seconds of runtime. The reported relative MIP gap at $t=300$~seconds was 88 percent. 

The proposed algorithm was run with a total time limit of 300~seconds, with the final solution identified after approximately 5~seconds; no subsequent improvement was observed. This was achieved using hyperparameters $\alpha = 0.25$, $\beta = 0.1$, $\gamma = 0.1$, and $\theta = 0.1$. Variations in the tested hyperparameters did not materially affect the quality of the obtained solution, and runtime differences were on the order of only a few seconds.

Both the route found using the proposed algorithm and the one found using Gurobi begin at the mandatory starting point, Prague Main Train Station. Gurobi then proceeded directly to the second mandatory point, Prague Castle, and on the way back, which is very similar, several points of interest are visited: Rudolfinum, Old Town Hall with Astronomical Clock, Church of Our Lady Before Týn, Municipal Haus and Jerusalem (Jubilee) Synagogue. 
The proposed algorithm suggests visiting Municipal Haus and Church of Our Lady Before Týn on the way to Prague Castle. The way back is then across Charles Bridge and Museum Complex of the National Museum before returning to the railway station.

The walking distance is 6,880 meters for the proposed algorithm and 6,489 meters for the Gurobi route, while the time spent at points of interest is 465 minutes for both the proposed algorithm and for Gurobi. The ten-hour limit was met in both cases.

\begin{figure}
    \centering
    \includegraphics[width=1\linewidth]{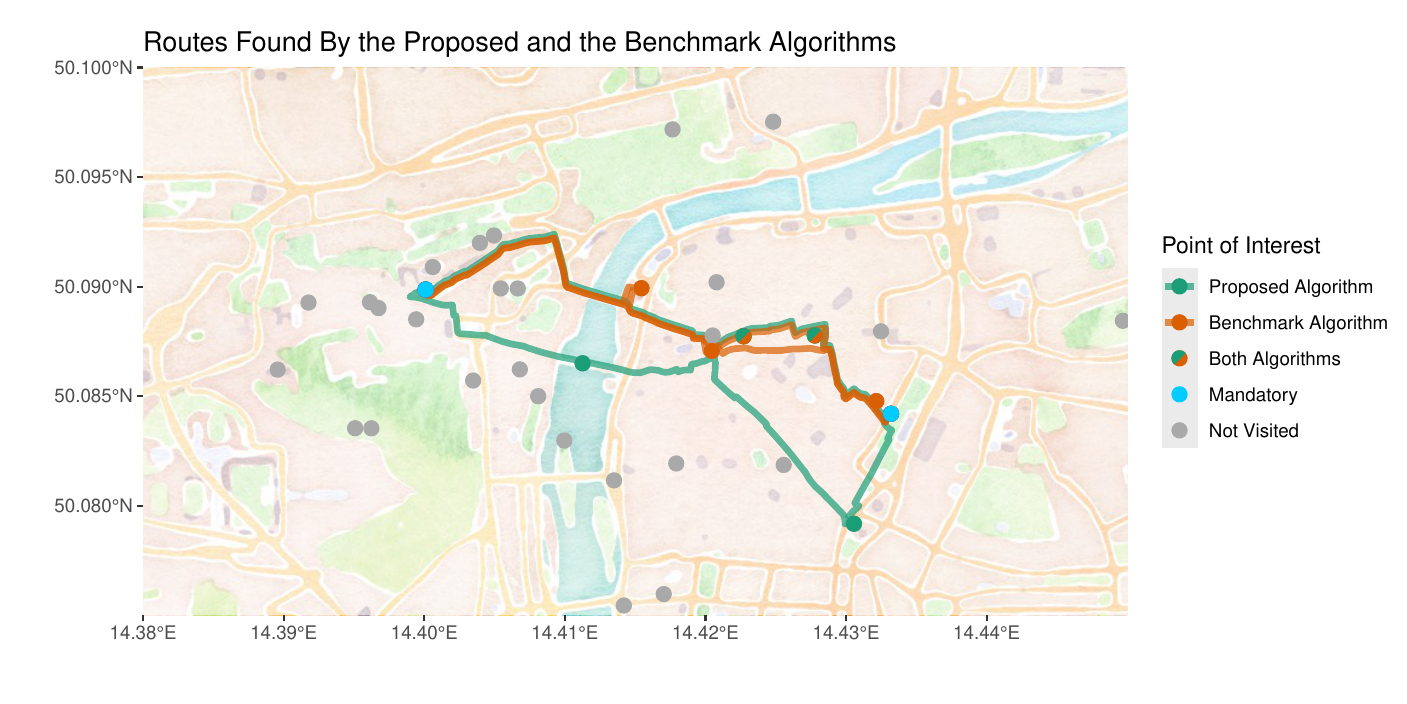}
    \caption{Comparison of routes found by the proposed and benchmark algorithms for the tourist trip design in Prague.}
    \label{fig:prague}
\end{figure}

\section{Conclusion}
\label{sec:con}

In this work, we introduced the fractional orienteering problem, a novel variant of the classical orienteering problem that maximizes the ratio of total time spent at visited nodes to the total travel time. This objective provides a natural and intuitive representation of time efficiency, which is particularly relevant in applications such as tourist trip planning. We formulated the problem as a fractional integer program with DFJ and MTZ subtour constraints and showed that it can be transformed into an equivalent linear formulation using the Charnes--Cooper transformation. Despite this reformulation, the problem remains computationally challenging due to its combinatorial nature and complex objective structure.

The computational experiments also revealed that finding optimal solution of the proposed Charnes--Cooper reformulations remains challenging even for moderately sized instances.  Although the DFJ formulation improves performance relative to the MTZ formulation, substantial optimality gaps remain for larger instances. 
To address these challenges, we proposed a tailored ant colony optimization heuristic capable of effectively exploring the solution space and escaping local optima. The pheromone-based learning mechanism enables the algorithm to identify beneficial combinations of nodes that may not appear attractive when considered individually, making it particularly well suited for the fractional objective structure of the problem.

The proposed fractional orienteering framework has direct applicability to tourist trip design, where travelers seek to maximize the quality of their experience relative to travel effort. Nevertheless, several limitations of the present study should be acknowledged. The model assumes deterministic travel and visiting times, considers a single tourist and a single route, and does not account for personal preferences beyond the time spent at individual points of interest. 

These limitations naturally suggest several directions for future research. From an optimization perspective, generating new valid inequalities, decomposition techniques, and branch-and-cut approaches may help overcome the large optimality gaps observed for the current exact models. On the heuristic side, future work may investigate alternative local search procedures, adaptive pheromone update mechanisms, and hybrid matheuristic approaches combining exact and heuristic methods. 

From the modeling perspective, future extensions could incorporate time-dependent or stochastic travel times, multiple transportation modes, multiple tourists, user-specific preferences, and multi-objective criteria. Such extensions would further enhance the realism of the model and broaden its applicability to practical decision-support systems.

\section*{Use of Artificial Intelligence}
\label{sec:ai}

Generative artificial intelligence tools were used to improve the grammar, clarity, and style of the manuscript. The authors reviewed and revised all AI-assisted text and take full responsibility for the content of the paper.

\section*{Funding}
\label{sec:fund}

The work on this paper was supported by the Czech Science Foundation under project 25-18028S and the personal and professional development support program of the Faculty of Informatics and Statistics, Prague University of Economics and Business.

\section*{Acknowledgements}
\label{sec:acknow}

We would like to thank Jan Pelikán for his valuable insights and Kateřina Holá for her help with the Prague case study.


\end{document}